\documentclass[11pt,a4paper,reqno]{amsart}

\usepackage{amsmath,amssymb,amsthm,mathrsfs}
\usepackage[margin=25mm]{geometry}
\usepackage{hyperref}

\numberwithin{equation}{section}

\newtheorem{theorem}{Theorem}
\newtheorem{lemma}{Lemma}
\theoremstyle{remark}
\newtheorem{remark}{Remark}

\title[Uniform Distribution of Products of Two Primes and $N = p_1 p_2 + \mathcal{P}_2$]{Uniform Distribution of Products of Two Primes in Arithmetic Progressions and Applications to Binary Additive Problems}
\author{F.\,Z.~Rakhmonov}
\address{A.\,Juraev Institute of Mathematics, National Academy of Sciences of Tajikistan, Dushanbe, Tajikistan}
\email{rakhmonov.firuz@gmail.com}

\begin{document}

\begin{abstract}
For $\alpha \in (\frac{1}{4}, \frac{1}{2})$, we establish an unconditional, uniform-in-$N$ level of distribution $\vartheta(\alpha) > \frac{1}{2}$ (attaining $\frac{6}{11} - \varepsilon$ at $\alpha = \frac{5}{11}$) for products of two primes $p_1 p_2 \equiv N \pmod{qr}$ with $p_1 \asymp N^\alpha$, $p_2 \asymp N^{1 - \alpha}$, and well-factorable squarefree moduli $qr \le N^{\vartheta(\alpha)}$. The proof avoids $\mathrm{GL}_2$ spectral theory and relies on Linnik's dispersion method, an elementary congruence identity, and individual bounds for Kloosterman sums. As applications, we deduce a lower bound for the number of representations $N = p_1 p_2 + \mathcal{P}_2$ directly from Richert's weighted sieve without Chen's switching principle, and sharpen the upper-sieve constant on the range $N^{1/4} < p_1 < N^{1/2}$ of Chen's switching sum from $4\ln 3$ to $\frac{1}{3} + \ln(25\sqrt{15}/2)$.
\end{abstract}

\maketitle

\section{Introduction and Statement of Results}

Let $N$ be a sufficiently large even integer, and let $\mathcal{P}_2$ denote the set of positive integers having at most two prime factors counted with multiplicity. In the study of additive problems with primes~\cite{HardyLittlewood1923,Vinogradov1952,Karatsuba1993}, the strongest unconditional approximation to the binary Goldbach conjecture $N = p_1 + p_2$ remains J.\,R.~Chen's theorem~\cite{Chen1973} (see also P.\,M.~Ross~\cite{Ross1975} and H.~Halberstam and H.-E.~Richert~\cite{HalberstamRichert1974}), asserting that every sufficiently large even integer is representable in the form $N = p + \mathcal{P}_2$. Chen's proof combines the linear sieve and Richert's weighted sieve~\cite{Richert1969} at level of distribution $\frac{1}{2}$ (supplied by the Bombieri--Vinogradov theorem) with the switching principle, which transforms the contribution of products of three primes into an upper-bound sifting problem for shifted products $N - p_1 p_2$.

Extending the level of distribution beyond $\vartheta = \frac{1}{2}$ for well-factorable moduli has been a central problem in sieve theory since the works of H.~Iwaniec~\cite{Iwaniec1980}, \'E.~Fouvry~\cite{Fouvry1984}, and E.~Bombieri, J.\,B.~Friedlander, and H.~Iwaniec~\cite{BFI1986}. For a fixed nonzero residue class $a$, Bombieri, Friedlander, and Iwaniec~\cite{BFI1986} reached level $\frac{4}{7} - \varepsilon$ for primes in arithmetic progressions using Kuznetsov's trace formula and estimates for sums of Kloosterman sums. In binary additive problems such as $N = p + \mathcal{P}_2$ or $N - p_1 p_2 \in \mathcal{P}_2$, however, the congruence takes the form $n \equiv N \pmod{d}$ with a residue class $N$ growing with the variables, so uniformity in $N$ is essential. Uniform-in-$N$ results beyond $\frac{1}{2}$ have been obtained by spectral methods: Fouvry~\cite{Fouvry1984} (applied to Chen's theorem by J.~Wu~\cite{Wu2004}) proved a uniform level $\frac{5(1 - \nu)}{9} - \varepsilon > \frac{1}{2}$ for convolutions with a small factor of size $N^\nu$ ($\nu \le \frac{1}{10}$), and more recently J.~Maynard~\cite{Maynard2020} and J.\,D.~Lichtman~\cite{Lichtman2023} established uniform-in-residue estimates for primes with triply well-factorable weights reaching level $\frac{153}{256} - \varepsilon$ via refined spectral large sieve estimates.

In the present paper we show that for products $p_1 p_2 \equiv N \pmod{qr}$ with $p_1 \asymp N^\alpha$, $p_2 \asymp N^{1 - \alpha}$, and $\alpha \in (\frac{1}{4}, \frac{1}{2})$, a uniform-in-$N$ level of distribution strictly exceeding $\frac{1}{2}$ can be obtained by classical analytic methods alone. The proof combines Linnik's dispersion method~\cite{Linnik1963}, the Barban--Davenport--Halberstam theorem, and the Weil--Estermann bound for individual Kloosterman sums~\cite{Weil1948,Estermann1961}. The key step is an elementary congruence identity (Lemma~\ref{lem:1}) that reduces the fraction $\frac{h n_0}{q_1 q_2 r}$ arising from Poisson summation to a single Kloosterman fraction, while the remaining exponential factor stays bounded in oscillation by an arbitrarily small power of $N$ uniformly in $N$ because $MK = N$.

Throughout the paper, $N$ denotes a sufficiently large even integer and $\mathscr{L} = \ln N$. We use standard notation: $p, p_1, p_2$ denote prime numbers; $(a, b)$ is the greatest common divisor of $a$ and $b$; $\varphi(q)$, $\mu(q)$, $\tau(q)$, $\tau_3(q)$, and $\Omega(n)$ denote Euler's totient, the M\"obius function, the divisor function, the ternary divisor function, and the total number of prime factors of $n$ counted with multiplicity; $\gamma_0 = 0.577215\dots$ is Euler's constant; $e(u) = e^{2\pi i u}$; $\overline{z}$ denotes the complex conjugate of $z \in \mathbb{C}$. For integers $u$ and $c \ge 1$ with $(u, c) = 1$, we denote by $u^*$ an integer satisfying $u u^* \equiv 1 \pmod c$ (the modulus $c$ being clear from the denominator). For integers $a, b$ and $c \ge 1$,
\[
S(a, b; c) = \sum_{\substack{x \bmod c \\ (x, c) = 1}} e\!\left(\frac{ax + b x^*}{c}\right)
\]
is the Kloosterman sum. We write $n \sim X$ for $X < n \le 2X$, and for a subinterval $I \subset (0, \infty)$ we set
\[
\pi(I) = \sum_{p \in I} 1,
\qquad
\pi(I; q, a) = \sum_{\substack{p \in I \\ p \equiv a \bmod q}} 1.
\]
We write $B = O(A)$ or $B \ll A$ to mean $|B| \le cA$ for a positive constant $c$, using subscripts to indicate parameter dependence when needed. Recall that the singular series of the binary Goldbach problem~\cite{HardyLittlewood1923} is
\[
\mathfrak{S}(N) = 2C_2 \prod_{\substack{p \mid N \\ p > 2}} \frac{p - 1}{p - 2},
\qquad
C_2 = \prod_{p > 2} \left(1 - \frac{1}{(p - 1)^2}\right) = 0.660161\dots.
\]

\begin{theorem}\label{thm:1}
Fix $\alpha \in (\frac{1}{4}, \frac{1}{2})$, $\delta \in (0, \frac{1}{4}]$, and $\varepsilon > 0$, and put
\begin{equation}\label{eq:1.1}
\vartheta(\alpha) = \frac{1}{2} + \min\!\left(\frac{2\alpha - \frac{1}{2}}{9},\; \frac{1}{2} - \alpha\right) - \varepsilon.
\end{equation}
Set $M = N^\alpha$, $K = N^{1 - \alpha}$, and let $I_1 \subset (M_1, (1 + \eta_1)M_1]$ and $I_2 \subset (K_1, (1 + \eta_2)K_1]$ be subintervals satisfying $\delta M \le M_1 \le M$, $\delta K \le K_1 \le K$, $\eta_1, \eta_2 \in (0, 1]$, $\eta_1 M_1 \le \frac{1}{4} M$, and $(1 + \eta_1)(1 + \eta_2) M_1 K_1 \le (1 - \delta) N$. Choose $0 < \varepsilon_1 < \frac{\varepsilon}{2}$ and set $R = N^{\alpha - \varepsilon_1}$, $Q = N^{\vartheta(\alpha) - \alpha + \varepsilon_1}$, so that $QR = N^{\vartheta(\alpha)}$. Then for any complex sequences $\{\lambda_q\}$, $\{\nu_r\}$ with $|\lambda_q|, |\nu_r| \le 1$, any $1 \le Q' \le Q$, $1 \le R' \le R$, and any fixed $A > 0$, the estimate
\begin{equation}\label{eq:1.2}
W(N; Q', R') = \sum_{\substack{q \sim Q',\, r \sim R' \\ \mu^2(qr) = 1,\, (qr, N) = 1}} \lambda_q \nu_r \left(\sum_{\substack{p_1 \in I_1,\, p_2 \in I_2 \\ p_1 p_2 \equiv N \bmod qr}} 1 - \frac{1}{\varphi(qr)} \sum_{\substack{p_1 \in I_1,\, p_2 \in I_2 \\ (p_1 p_2, qr) = 1}} 1\right)
\ll \frac{N}{\mathscr{L}^A}
\end{equation}
holds unconditionally and uniformly in sufficiently large even integers $N$, with an implied constant depending only on $\alpha, \delta, \varepsilon, \varepsilon_1, A$ (and uniformly for $\alpha$ in any fixed compact subinterval of $(\frac{1}{4}, \frac{1}{2})$).
\end{theorem}

\begin{remark}
The exponent~\eqref{eq:1.1} attains its maximum $\vartheta(\frac{5}{11}) = \frac{6}{11} - \varepsilon = 0.545\dots - \varepsilon$ at $\alpha = \frac{5}{11}$. The two branches in~\eqref{eq:1.1} correspond to the two conditions restricting $\vartheta(\alpha)$ in the proof: the off-diagonal Kloosterman estimate requires $R^{1/2} M^{1/4} Q^{9/4} \ll K N^{-\varepsilon}$ (yielding $\vartheta(\alpha) < \frac{1}{2} + \frac{2\alpha - 1/2}{9}$), whereas the cross term and the diagonal terms arising after the Cauchy--Schwarz inequality require $QR \ll K N^{-\varepsilon}$ (yielding $\vartheta(\alpha) < 1 - \alpha$).
\end{remark}

Choosing $\alpha = 0.452$ (close to the optimal value $\frac{5}{11}$) in Theorem~\ref{thm:1} gives a uniform well-factorable level of distribution $QR = N^{0.544}$. As shown in Section~4, this level suffices to deduce a positive lower bound in Richert's weighted sieve directly without Chen's switching principle.

\begin{theorem}\label{thm:2}
For every sufficiently large even integer $N$,
\[
\#\bigl\{(p_1, p_2) : \tfrac{1}{2} N^{0.452} < p_1 \le \tfrac{3}{4} N^{0.452},\; \tfrac{1}{2} N^{0.548} < p_2 \le N^{0.548},\; N - p_1 p_2 \in \mathcal{P}_2\bigr\}
\gg \frac{N}{\mathscr{L}^3}.
\]
\end{theorem}

Applying Theorem~\ref{thm:1} across the entire range $\alpha \in (\frac{1}{4}, \frac{1}{2})$ in Iwaniec's well-factorable upper-bound linear sieve~\cite{Iwaniec1980} also sharpens the upper estimate for the balanced part of Chen's switching sum,
\[
A_2^*(N) = \#\bigl\{(p_1, p_2) : N^{1/4} < p_1 < N^{1/2},\; p_1 p_2 < N,\; N - p_1 p_2 \text{ prime}\bigr\}.
\]

\begin{theorem}\label{thm:3}
For every sufficiently large even integer $N$,
\[
A_2^*(N) \le \bigl(C_0 + o(1)\bigr)\,\mathfrak{S}(N)\,\frac{N}{\mathscr{L}^2},
\]
where, with $\vartheta_0(\alpha) = \frac{1}{2} + \min\bigl(\frac{2\alpha - 1/2}{9}, \frac{1}{2} - \alpha\bigr)$,
\[
C_0 = \int_{1/4}^{1/2} \frac{2}{\vartheta_0(\alpha)}\,\frac{d\alpha}{\alpha(1 - \alpha)} = \frac{1}{3} + \ln\!\left(\frac{25\sqrt{15}}{2}\right) = 4.21308\dots.
\]
\end{theorem}

For comparison, the Bombieri--Vinogradov level $\vartheta_0(\alpha) = \frac{1}{2}$ yields the constant $4\ln 3 = 4.394\dots$ on the same range $N^{1/4} < p_1 < N^{1/2}$.

\section{Auxiliary Lemmas}

In this section we establish the congruence identity, the Fourier separation lemma, the Kloosterman sum bound, and the mean-value estimates needed for the proof of Theorem~\ref{thm:1}.

\begin{lemma}\label{lem:1}
Let $q_1, q_2, r$ be pairwise coprime positive integers, let $p_1, p_1'$ be coprime positive integers satisfying $p_1' = p_1 + \ell r$ with $\ell \ne 0$, and assume $(p_1 p_1', q_1 q_2 r) = 1$. Let $N$ be an integer, and let $n_0 \pmod{q_1 q_2 r}$ be the unique solution of the system of congruences
\[
p_1 n_0 \equiv N \pmod{q_1 r},
\qquad
p_1' n_0 \equiv N \pmod{q_2 r}.
\]
Then for every integer $h$,
\begin{equation}\label{eq:2.1}
\frac{h n_0}{q_1 q_2 r} \equiv \frac{h N}{r p_1 q_1 q_2} - \frac{h \ell N (q_1 p_1')^*}{p_1 q_2} \pmod 1.
\end{equation}
\end{lemma}

\begin{proof}
Since $q_1, q_2, r$ are pairwise coprime and $p_1' \equiv p_1 \pmod r$, the Chinese remainder theorem gives
\[
\frac{h n_0}{q_1 q_2 r}
\equiv \frac{h N (p_1 q_2 r)^*}{q_1} + \frac{h N (p_1' q_1 r)^*}{q_2} + \frac{h N (p_1 q_1 q_2)^*}{r} \pmod 1.
\]
Apply the reciprocity identity $\frac{a^*}{b} + \frac{b^*}{a} \equiv \frac{1}{ab} \pmod 1$ with $a = p_1 q_1 q_2$ and $b = r$ to the third term:
\[
\frac{h N (p_1 q_1 q_2)^*}{r}
\equiv \frac{h N}{r p_1 q_1 q_2} - \frac{h N r^*}{p_1 q_1 q_2} \pmod 1.
\]

Since $q_1, q_2, p_1$ are pairwise coprime, decompose $-\frac{h N r^*}{p_1 q_1 q_2}$ by the Chinese remainder theorem into fractions with denominators $q_1$, $q_2$, and $p_1$. The terms with denominator $q_1$ cancel identically: $\frac{h N (p_1 q_2 r)^*}{q_1} - \frac{h N (p_1 q_2 r)^*}{q_1} = 0$. The terms with denominator $q_2$ combine to
\[
\frac{h N (q_1 r)^*}{q_2}\bigl((p_1')^* - p_1^*\bigr)
\equiv \frac{h N (q_1 r)^*}{q_2}\,(p_1 - p_1')\,(p_1 p_1')^*
\equiv -\frac{h \ell N (q_1 p_1 p_1')^*}{q_2} \pmod 1,
\]
because $p_1 - p_1' = -\ell r$.

In the remaining term $-\frac{h N (q_1 q_2 r)^*}{p_1}$, the relation $\ell r = p_1' - p_1 \equiv p_1' \pmod{p_1}$ together with $(p_1, p_1') = 1$ implies $r^* \equiv \ell (p_1')^* \pmod{p_1}$. Hence this term equals $-\frac{h \ell N (q_1 q_2 p_1')^*}{p_1} \pmod 1$. Recombining the fractions with coprime denominators $p_1$ and $q_2$ via the Chinese remainder theorem gives
\[
-\frac{h \ell N (q_1 p_1 p_1')^*}{q_2} - \frac{h \ell N (q_1 q_2 p_1')^*}{p_1}
\equiv -\frac{h \ell N (q_1 p_1')^*}{p_1 q_2} \pmod 1,
\]
since $(q_1 p_1', p_1 q_2) = 1$. This establishes~\eqref{eq:2.1}.
\end{proof}

\begin{lemma}\label{lem:2}
Let $T \ge 1$. For any real numbers $\xi, \eta \in [-1, 1]$, there exist a nonnegative integrable function $M_T(u)$ on $\mathbb{R}$ satisfying $\int_{-\infty}^{\infty} M_T(u)\, du \ll T$ and complex-valued functions $\gamma_u(\xi)$ with $|\gamma_u(\xi)| \le 1$ (independent of $\eta$) such that
\begin{equation}\label{eq:2.2}
e(T \xi \eta) = \int_{-\infty}^{\infty} M_T(u)\, \gamma_u(\xi)\, e(u \eta)\, du.
\end{equation}
\end{lemma}

\begin{proof}
Fix a smooth function $\psi \in C_c^\infty[-2, 2]$ with $\psi(t) = 1$ on $[-1, 1]$, and let $\widehat{\psi}(v)$ denote its Fourier transform. By Fourier inversion, $\psi(\eta) = \int_{-\infty}^{\infty} \widehat{\psi}(v) e(v\eta)\, dv$. Therefore, for $\xi, \eta \in [-1, 1]$,
\[
e(T\xi\eta) = \psi(\eta) e(T\xi\eta) = \int_{-\infty}^{\infty} \widehat{\psi}(v) e\bigl((v + T\xi)\eta\bigr)\, dv = \int_{-\infty}^{\infty} \widehat{\psi}(u - T\xi)\, e(u\eta)\, du.
\]

Set $M_T(u) = \sup_{|\xi| \le 1} |\widehat{\psi}(u - T\xi)|$ and define $\gamma_u(\xi) = \widehat{\psi}(u - T\xi)/M_T(u)$ when $M_T(u) > 0$, and $\gamma_u(\xi) = 0$ otherwise. Integrating by parts twice yields $|\widehat{\psi}(v)| \ll (1 + |v|)^{-2}$. Hence $M_T(u) \ll 1$ for $|u| \le T + 1$, whereas for $|u| > T + 1$ we have $|u - T\xi| \ge |u| - T \ge 1$ and $M_T(u) \ll (|u| - T)^{-2}$. Integrating over $u \in \mathbb{R}$ gives $\int_{-\infty}^{\infty} M_T(u)\, du \ll T$.
\end{proof}

\begin{lemma}\label{lem:3}
Let $\omega \in C_c^\infty[\frac{1}{2}, \frac{5}{2}]$ be a fixed smooth function, let $P_0, Q_0, R_0 \ge 1$, let $c, k, \ell$ be nonzero integers, and let $d \ge 1$ be a positive integer satisfying $P_0 Q_0 \ge \frac{1}{2} |\ell| R_0$. Then for every $\varepsilon > 0$,
\begin{multline}\label{eq:2.3}
\sum_{q_2 \sim Q_0} \sum_{\substack{p_1 \sim P_0 \\ (kd, p_1 q_2) = 1}}
\left|\sum_{\substack{r_1 \ge 1 \\ (p_1 + \ell d r_1,\, p_1 q_2) = 1}} \omega\!\left(\frac{d r_1}{R_0}\right) e\!\left(\frac{c\,(k(p_1 + \ell d r_1))^*}{p_1 q_2}\right)\right|\\
\ll_{\omega, \varepsilon} \bigl(R_0 + (P_0 Q_0)^{3/2}\bigr)\, (2 |c \ell| d P_0 Q_0)^\varepsilon.
\end{multline}
\end{lemma}

\begin{proof}
Fix $q_2 \sim Q_0$ and $p_1 \sim P_0$ with $(kd, p_1 q_2) = 1$. Put $M_0 = p_1 q_2$, $g_0 = (\ell, M_0)$, and $c' \equiv c k^* \pmod{M_0}$. Since $(k, M_0) = 1$, we have $(c', M_0) = (c, M_0)$. The condition $(p_1 + \ell d r_1, M_0) = 1$ forces $(p_1, g_0) = 1$, so $g_0 \mid q_2$.

Write $\ell = g_0 \ell_1$ and $m = M_0 / g_0$. Then $(\ell_1 d, m) = 1$ and $m = p_1 (q_2 / g_0) \ge \frac{P_0 Q_0}{|\ell|} \ge \frac{1}{2} R_0$. Because $p_1 + \ell d r_1 \equiv p_1 \pmod{g_0}$ and $(p_1, g_0) = 1$, the condition $(p_1 + \ell d r_1, M_0) = 1$ is equivalent to $(p_1 + \ell d r_1, m) = 1$, and the summand $e\!\left(\frac{c'(p_1 + \ell d r_1)^*}{M_0}\right)$ is periodic in $r_1$ modulo $m$.

Apply Poisson summation modulo $m$ to the inner sum over $r_1 \in \mathbb{Z}$ (note that $r_1 \ge 1$ is automatic from $d \ge 1$ and $\operatorname{supp}\omega \subset [\frac{1}{2}, \frac{5}{2}]$). This gives
\[
\frac{R_0}{d m} \sum_{j \in \mathbb{Z}} \widehat{\omega}\!\left(\frac{j R_0}{d m}\right) \sum_{\substack{u \bmod m \\ (p_1 + \ell d u,\, m) = 1}} e\!\left(\frac{c'\,(p_1 + \ell d u)^*}{M_0} + \frac{j u}{m}\right),
\]
where $\widehat{\omega}(t) = \int_{-\infty}^{\infty} \omega(x) e(-tx)\, dx \ll_{\omega, B} (1 + |t|)^{-B}$ for every fixed $B \ge 1$. For any fixed $C > 0$, truncating the sum over $j$ at $|j| \le J_d = \frac{d m}{R_0} (2 d P_0 Q_0)^\varepsilon$ introduces an error $O_{\omega, \varepsilon, C}((P_0 Q_0)^{-C})$.

As $u$ runs modulo $m$ with $(p_1 + \ell d u, m) = 1$, the residue $x \equiv p_1 + g_0 \ell_1 d u \pmod{M_0}$ runs bijectively over all reduced residue classes modulo $M_0$ satisfying $x \equiv p_1 \pmod{g_0}$, because $(\ell_1 d, m) = 1$. Writing $x - p_1 = g_0 y$ with $y \bmod m$, we have $u \equiv (\ell_1 d)^* y \pmod m$, so
\[
\frac{j u}{m} \equiv \frac{j (\ell_1 d)^* y}{m} = \frac{j (\ell_1 d)^*(x - p_1)}{M_0} \pmod 1.
\]
Detecting $x \equiv p_1 \pmod{g_0}$ by $\frac{1}{g_0} \sum_{b \bmod g_0} e\!\left(\frac{b(x - p_1)}{g_0}\right)$ transforms the inner exponential sum into
\[
\frac{1}{g_0} \sum_{b \bmod g_0} e\!\left(-\frac{b p_1}{g_0} - \frac{j (\ell_1 d)^* p_1}{M_0}\right) S\bigl(c',\; b m + j (\ell_1 d)^*;\; M_0\bigr).
\]

For $j = 0$ and $b = 0$, the Ramanujan sum satisfies $|S(c', 0; M_0)| \le (c', M_0) = (c, M_0)$. For every pair $(j, b) \ne (0, 0)$, the Weil--Estermann bound~\cite{Weil1948,Estermann1961} gives
\[
\bigl|S\bigl(c',\; b m + j (\ell_1 d)^*;\; M_0\bigr)\bigr|
\le \bigl(c',\, b m + j (\ell_1 d)^*,\, M_0\bigr)^{1/2} M_0^{1/2} \tau(M_0)
\le (c, M_0)^{1/2} M_0^{1/2} \tau(M_0).
\]
Since $d m \ge m \ge \frac{1}{2} R_0$, we have $\frac{R_0}{d m} \ll 1$ and $\frac{R_0}{d m} J_d = (2 d P_0 Q_0)^\varepsilon$. Summing over $b \bmod g_0$ and $|j| \le J_d$ bounds the inner sum over $r_1$ by
\[
\ll \frac{R_0}{d M_0} (c, M_0) + (c, M_0)^{1/2} M_0^{1/2} \tau(M_0) (2 d P_0 Q_0)^\varepsilon.
\]

Finally, sum this estimate over $p_1 \sim P_0$ and $q_2 \sim Q_0$. Using $\sum_{n \asymp P_0 Q_0} \tau(n)^2 (c, n) \ll P_0 Q_0 (|c| P_0 Q_0)^\varepsilon$ together with the Cauchy--Schwarz inequality, we obtain
\begin{multline*}
\sum_{q_2 \sim Q_0} \sum_{p_1 \sim P_0} \left(\frac{R_0}{d p_1 q_2} (c, p_1 q_2) + (c, p_1 q_2)^{1/2} (p_1 q_2)^{1/2} \tau(p_1 q_2) (2 d P_0 Q_0)^\varepsilon\right)\\
\ll \bigl(R_0 + (P_0 Q_0)^{3/2}\bigr) (2 |c| d P_0 Q_0)^\varepsilon,
\end{multline*}
which proves~\eqref{eq:2.3}.
\end{proof}

\begin{lemma}\label{lem:4}
Let $\alpha \in (\frac{1}{4}, \frac{1}{2})$ and $\delta \in (0, \frac{1}{4}]$ be fixed, $M = N^\alpha$, $K = N^{1-\alpha}$, and let $I_1 \subset (\delta M, 2M]$, $I_2 \subset (\delta K, 2K]$.
\begin{enumerate}
\item For every fixed $A > 0$, setting $Q_1 = N^{1/2} \mathscr{L}^{-(A + 2)}$, uniformly in sufficiently large even integers $N$,
\begin{equation}\label{eq:2.4}
\sum_{\substack{a \le Q_1 \\ (a, N) = 1}} \left|\sum_{\substack{p_1 \in I_1,\, p_2 \in I_2 \\ p_1 p_2 \equiv N \bmod a}} 1 - \frac{1}{\varphi(a)} \sum_{\substack{p_1 \in I_1,\, p_2 \in I_2 \\ (p_1 p_2, a) = 1}} 1\right|
\ll_{\alpha, \delta, A} \frac{N}{\mathscr{L}^A}.
\end{equation}
\item For every $1 \le Y \le 3M$ and every fixed $B > 0$,
\begin{equation}\label{eq:2.5}
\sum_{m \sim Y} \frac{\tau(m)}{m} \sum_{(u, m) = 1} \left(\pi(I_1; m, u) - \frac{\pi(I_1)}{\varphi(m)}\right)^2
\ll_B M \mathscr{L}^{B + 4} + \frac{M^2}{Y \mathscr{L}^B}.
\end{equation}
\end{enumerate}
\end{lemma}

\begin{proof}
1. Expanding the congruence $p_1 p_2 \equiv N \pmod a$ by Dirichlet characters modulo $a$ and separating the principal character $\chi_0 \pmod a$, we see that the left-hand side of~\eqref{eq:2.4} does not exceed
\[
\sum_{a \le Q_1} \frac{1}{\varphi(a)} \sum_{\chi \ne \chi_0 \bmod a} \left|\sum_{p_1 \in I_1} \chi(p_1)\right| \left|\sum_{p_2 \in I_2} \chi(p_2)\right|.
\]

Let $\chi^* \pmod{q^*}$ ($2 \le q^* \le Q_1$) be the primitive character inducing $\chi$. For sufficiently large $N$, we have $\delta K > Q_1$ and $(\delta M)^2 > Q_1$. Therefore $\sum_{p_2 \in I_2} \chi(p_2) = \sum_{p_2 \in I_2} \chi^*(p_2)$ identically, while $\bigl|\sum_{p_1 \in I_1} (\chi(p_1) - \chi^*(p_1))\bigr|$ is at most $1$ if $a$ has a prime divisor $p_1 \in I_1$ and vanishes otherwise. By the Cauchy--Schwarz inequality and orthogonality,
\[
\frac{1}{\varphi(a)} \sum_{\chi \bmod a} \left|\sum_{p_2 \in I_2} \chi(p_2)\right|
\le \left(\sum_{(u, a) = 1} \pi(I_2; a, u)^2\right)^{1/2}
\ll \frac{K}{a^{1/2}}.
\]
Hence replacing $\chi$ by $\chi^*$ changes the sum by at most
\[
O\!\left(K \sum_{p_1 \in I_1} p_1^{-1/2} \sum_{b \le Q_1 / p_1} b^{-1/2}\right)
\ll K Q_1^{1/2} \ll N^{5/4 - \alpha} \ll \frac{N}{\mathscr{L}^A},
\]
since $\alpha > \frac{1}{4}$.

Write $a = q^* b$ and use $\sum_{b \le Q_1 / q^*} \varphi(b)^{-1} \ll \mathscr{L}$. The reduced sum is then bounded by
\[
\mathscr{L} \sum_{2 \le q^* \le Q_1} \frac{1}{\varphi(q^*)} \sum_{\chi^* \bmod q^*}^* \left|\sum_{p_1 \in I_1} \chi^*(p_1)\right| \left|\sum_{p_2 \in I_2} \chi^*(p_2)\right|.
\]
Set $A_1 = 2A + 4$. For $2 \le q^* \le \mathscr{L}^{A_1}$, the Siegel--Walfisz theorem~\cite[Ch.~22]{Davenport2000} (see also~\cite{Karatsuba1993}) bounds the two sums by $O(M \mathscr{L}^{-A_1})$ and $O(K \mathscr{L}^{-A_1})$, contributing $O(N \mathscr{L}^{-A})$. For $\mathscr{L}^{A_1} < q^* \le Q_1$, split the range into dyadic intervals $q^* \sim Q^*$, use $\varphi(q^*)^{-1} \ll (\ln \mathscr{L}) / Q^*$, and apply the Cauchy--Schwarz inequality with the multiplicative large sieve~\cite[Ch.~27]{Davenport2000} (cf.~also~\cite{RakhmonovZ1993} for mean-value estimates of character sums over primes). This gives
\begin{multline*}
\mathscr{L} \ln \mathscr{L} \sum_{Q^*} \frac{1}{Q^*} \bigl((Q^{*2} + M) M\bigr)^{1/2} \bigl((Q^{*2} + K) K\bigr)^{1/2}\\
\ll (\mathscr{L} \ln \mathscr{L}) Q_1 N^{1/2} + N^{1 - \alpha/2} \mathscr{L}^3 + N \mathscr{L}^{1 - A_1}\ln \mathscr{L}
\ll \frac{N}{\mathscr{L}^A},
\end{multline*}
because $Q_1 = N^{1/2} \mathscr{L}^{-(A + 2)}$ and $\alpha \in (\frac{1}{4}, \frac{1}{2})$.

2. By the Barban--Davenport--Halberstam theorem~\cite[Ch.~29]{Davenport2000} applied on $I_1 \subset (0, 2M]$ (noting that for $2M < m \le 6M$ we have $\pi(I_1; m, u) \in \{0, 1\}$, so the contribution of $m > 2M$ is trivially $O(Y M)$), for every $1 \le Y \le 3M$ and every fixed $B_1 > 0$,
\[
V(Y) = \sum_{m \sim Y} \sum_{(u, m) = 1} \left(\pi(I_1; m, u) - \frac{\pi(I_1)}{\varphi(m)}\right)^2
\ll_{B_1} Y M \mathscr{L} + \frac{M^2}{\mathscr{L}^{B_1}}.
\]

Let $E(m)$ denote the inner sum over $(u, m) = 1$. Since $\pi(I_1; m, u) \ll M/m + 1$, $\pi(I_1) \ll M / \mathscr{L}$, and $m \le 6M$, we have the trivial estimate $E(m) \ll M^2 / m$. Put $B_2 = B + 3$ and separate the terms with $\tau(m) \le \mathscr{L}^{B_2}$ and $\tau(m) > \mathscr{L}^{B_2}$. The first range contributes at most
\[
\frac{\mathscr{L}^{B_2}}{Y} V(Y) \ll M \mathscr{L}^{B_2 + 1} + \frac{M^2}{Y \mathscr{L}^{B_1 - B_2}}.
\]
On the second range, Chebyshev's inequality gives
\[
\sum_{\substack{m \sim Y \\ \tau(m) > \mathscr{L}^{B_2}}} \frac{\tau(m)}{m} \cdot \frac{M^2}{m}
\le \frac{M^2}{Y^2 \mathscr{L}^{B_2}} \sum_{m \sim Y} \tau(m)^2
\ll \frac{M^2 \mathscr{L}^3}{Y \mathscr{L}^{B_2}}
= \frac{M^2}{Y \mathscr{L}^B}.
\]
Choosing $B_1 = B + B_2 = 2B + 3$ establishes~\eqref{eq:2.5}.
\end{proof}

\section{Proof of Theorem~\ref{thm:1}}

Throughout this section we fix $\varepsilon_2 = \frac{1}{16}\min(\varepsilon, \varepsilon_1)$. All implied constants may depend on the fixed parameters $\alpha, \delta, \varepsilon, \varepsilon_1, A$ and on the fixed smooth functions introduced below.

\subsection{Reduction via the dispersion method}

Consider first the case $Q' R' \le M$. Every modulus $a = qr \le 4M$ admits at most $\tau(a)$ factorizations, and $|\lambda_q|, |\nu_r| \le 1$. Separate the moduli with $\tau(a) \le \mathscr{L}^{A + 5}$ and $\tau(a) > \mathscr{L}^{A + 5}$. On the first range, Lemma~\ref{lem:4}(1) (with $A$ replaced by $2A + 5$) gives $O(N \mathscr{L}^{-A})$. On the second range, combining Chebyshev's inequality with the trivial bound $O(N \ln \mathscr{L} / a)$ and $\sum_{a \le 4M} \tau(a)^2 / a \ll \mathscr{L}^4$ again yields $O(N \mathscr{L}^{-A})$, which proves~\eqref{eq:1.2} for $Q' R' \le M$.

Assume henceforth that $Q' R' > M$. Since $\varepsilon_1 < \frac{\varepsilon}{2}$ and $\vartheta(\alpha) - \alpha + \varepsilon_1 < \alpha - \frac{\varepsilon}{2}$ for all $\alpha \in (\frac{1}{4}, \frac{1}{2})$, we have $2Q', \frac{5}{2} R' < \delta M \le M_1 < K_1$ for sufficiently large $N$. Consequently, every prime $p_1 \in I_1$ and $p_2 \in I_2$ satisfies $(p_1, qr) = (p_2, qr) = 1$ for all $q \sim Q'$ and $r \sim R'$.

Because $(\delta M)^4 = \delta^4 N^{4\alpha} > N$, the interval $I_1$ contains at most three prime divisors of $N$. For any such prime $p_1 \mid N$, the congruence $p_1 p_2 \equiv N \pmod{qr}$ reduces to $qr \mid (p_2 - N/p_1)$. Since $p_1 p_2 \le (1 + \eta_1)(1 + \eta_2) M_1 K_1 \le (1 - \delta) N < N$, we have $p_2 \ne N/p_1$, so each $p_2 \in I_2$ admits at most $\tau_3(|p_2 - N/p_1|) \ll N^{\varepsilon_2}$ solutions $(q, r)$. Removing all primes $p_1 \mid N$ from $I_1$ therefore alters $W(N; Q', R')$ by $O(K N^{\varepsilon_2}) \ll N^{3/4 + \varepsilon_2}$. Let $I_1^*$ denote the resulting set of primes, and put $\pi(I_1^*) = |I_1^*|$.

Write $W(N; Q', R')$ with $(r, p_2)$ on the outside and retain the condition $(p_2, q) = 1$ inside the sum over $q$. Choose fixed nonnegative smooth functions $\omega_1 \in C_c^\infty[1 - \frac{\delta}{4}, 1 + \eta_2 + \frac{\delta}{4}]$ with $\omega_1(x) = 1$ on $[1, 1 + \eta_2]$, and $\omega \in C_c^\infty[\frac{1}{2}, \frac{5}{2}]$ with $\omega(x) = 1$ on $[1, 2]$. Apply the Cauchy--Schwarz inequality over $r \sim R'$ and $p_2 \in I_2$. Dropping the primality of $p_2$ and the condition $\mu^2(r) = 1$ by positivity, and majorizing the summation ranges by $\omega_1(n / K_1)$ and $\omega(r / R')$, we obtain
\begin{equation}\label{eq:3.1}
|W(N; Q', R')|^2 \ll R' K\, J + N^{3/2 + 2\varepsilon_2},
\end{equation}
where
\[
J = \sum_{\substack{r \ge 1 \\ (r, N) = 1}} \omega\!\left(\frac{r}{R'}\right) \sum_{\substack{n \ge 1 \\ (n, r) = 1}} \omega_1\!\left(\frac{n}{K_1}\right)
\left|\sum_{\substack{q \sim Q' \\ \mu^2(q) = 1,\, (q, rN) = 1 \\ (q, n) = 1}} \lambda_q \left(\sum_{\substack{p_1 \in I_1^* \\ p_1 n \equiv N \bmod qr}} 1 - \frac{\pi(I_1^*)}{\varphi(qr)}\right)\right|^2.
\]
Note that every $r$ in the support of $\omega(r/R')$ satisfies $\frac{1}{2} R' \le r \le \frac{5}{2} R' < \delta M \le M_1$. Expanding the square gives $J = J_1 - 2\operatorname{Re} J_2 + J_3$.

Estimate first the diagonal terms $q_1 = q_2 = q$ in $J_1$. The congruences $p_1 n \equiv p_1' n \equiv N \pmod{qr}$ imply $p_1 \equiv p_1' \pmod{qr}$. Since $p_1, p_1' \in I_1^* \subset (M_1, (1 + \eta_1)M_1]$ and $qr > \frac{1}{2} Q' R' > \frac{1}{2} M$, we have $|p_1 - p_1'| < \eta_1 M_1 \le \frac{1}{4} M < qr$, whence $p_1 = p_1'$. For every $p_1 \in I_1^*$ and $n \in \operatorname{supp}\omega_1(\cdot/K_1)$,
\[
p_1 n \le (1 + \eta_1) M_1 \left(1 + \eta_2 + \frac{\delta}{4}\right) K_1
\le (1 - \delta) N + \frac{\delta}{4}(1 + \eta_1) M_1 K_1
\le \left(1 - \frac{3\delta}{4}\right) N < N,
\]
so $0 < N - p_1 n < N$. Each pair $(p_1, n)$ determines at most $\tau_3(N - p_1 n) \ll N^{\varepsilon_2}$ pairs $(q, r)$ with $qr \mid (N - p_1 n)$. Thus the diagonal $q_1 = q_2$ contributes $O(N^{1 + \varepsilon_2})$ to $J_1$, and its contribution to $|W(N; Q', R')|$ is at most
\begin{equation}\label{eq:3.2}
\bigl(R' K \cdot N^{1 + \varepsilon_2}\bigr)^{1/2}
= N \left(\frac{R'}{M}\right)^{1/2} N^{\varepsilon_2 / 2}
\le N \left(\frac{R}{M}\right)^{1/2} N^{\varepsilon_2 / 2}
= N^{1 - \varepsilon_1 / 2 + \varepsilon_2 / 2}
\le N^{1 - \varepsilon_1 / 4}.
\end{equation}

\subsection{Evaluation of the main terms}

We now evaluate $J_1$, $J_2$, and $J_3$ for pairs $(q_1, q_2)$ with $q_1, q_2 \sim Q'$, $\mu^2(q_1) = \mu^2(q_2) = 1$, and $(q_1 q_2, rN) = 1$. Set $g = (q_1, q_2)$ and write $q_1 = g\tilde{q}_1$, $q_2 = g\tilde{q}_2$ with $(\tilde{q}_1, \tilde{q}_2) = 1$. Since $q_1, q_2$ are squarefree and $(q_1 q_2, r) = 1$, the four integers $g, \tilde{q}_1, \tilde{q}_2, r$ are pairwise coprime.

In $J_3$, detecting $(n, q_1 q_2 r) = 1$ by M\"obius inversion yields
\[
\sum_{\substack{n \ge 1 \\ (n, q_1 q_2 r) = 1}} \omega_1\!\left(\frac{n}{K_1}\right)
= \frac{\varphi(g \tilde{q}_1 \tilde{q}_2 r)}{g \tilde{q}_1 \tilde{q}_2 r}\, K_1 \widehat{\omega}_1(0) + O\bigl(\tau(q_1 q_2 r)\bigr).
\]
Multiplying by $\frac{\pi(I_1^*)^2}{\varphi(q_1 r)\varphi(q_2 r)}$ and using $\frac{\varphi(g\tilde{q}_1 \tilde{q}_2 r)}{\varphi(g\tilde{q}_1 r)\varphi(g\tilde{q}_2 r)} = \frac{1}{\varphi(gr)}$, we find that the main term of $J_3$ is
\[
U_3 = K_1 \widehat{\omega}_1(0) \sum_{r, q_1, q_2} \omega\!\left(\frac{r}{R'}\right) \frac{\lambda_{q_1}\overline{\lambda_{q_2}}}{(q_1 q_2 / g) r}\, \frac{\pi(I_1^*)^2}{\varphi(gr)}.
\]
The remainder $O(\tau(q_1 q_2 r))$ contributes $O\bigl(R' Q'^2 \frac{M^2}{(Q' R')^2} N^{\varepsilon_2}\bigr) = O(M^2 R'^{-1} N^{\varepsilon_2}) \ll N^{1 + \varepsilon_2}$, which satisfies~\eqref{eq:3.2}.

In $J_2$, the congruence $p_1 n \equiv N \pmod{q_1 r}$ forces $(n, q_1 r) = 1$ and hence $(n, g) = 1$, so $(n, q_2) = 1$ reduces to $(n, \tilde{q}_2) = 1$. Replacing $(n, \tilde{q}_2) = 1$ by $\sum_{d \mid (n, \tilde{q}_2)} \mu(d)$ and applying Poisson summation modulo $d q_1 r$ to the sum over $n$, we find that the term $h = 0$ yields
\[
\sum_{d \mid \tilde{q}_2} \frac{\mu(d)}{d} \cdot \frac{K_1 \widehat{\omega}_1(0)}{q_1 r} \cdot \frac{\pi(I_1^*)^2}{\varphi(q_2 r)}
= \frac{\varphi(\tilde{q}_2)}{\tilde{q}_2}\,\frac{K_1 \widehat{\omega}_1(0)}{q_1 r\, \varphi(g)\varphi(\tilde{q}_2)\varphi(r)}\,\pi(I_1^*)^2
= \frac{K_1 \widehat{\omega}_1(0)}{(q_1 q_2 / g) r}\,\frac{\pi(I_1^*)^2}{\varphi(gr)}.
\]
Thus the main term $U_2$ of $J_2$ satisfies $U_2 = U_3$.

For the terms with $h \ne 0$ in $J_2$, truncating at $|h| \le \frac{d q_1 r}{K_1} N^{\varepsilon_2}$ and estimating trivially bounds the inner error for each $(r, q_1, q_2, d, p_1)$ by $O(N^{\varepsilon_2})$. Summing over $p_1 \in I_1^*$, $d \mid \tilde{q}_2$, $q_1, q_2 \sim Q'$, and $r \asymp R'$ shows that the remainder $E_2$ of $J_2$ satisfies $E_2 \ll R' Q'^2 \frac{M}{Q' R'} \cdot M N^{3\varepsilon_2} = M^2 Q' N^{3\varepsilon_2}$. Its contribution to $|W(N; Q', R')|$ is
\[
\bigl(R' K \cdot M^2 Q' N^{3\varepsilon_2}\bigr)^{1/2}
= N \left(\frac{Q' R'}{K}\right)^{1/2} N^{3\varepsilon_2 / 2}
\le N \left(\frac{QR}{K}\right)^{1/2} N^{3\varepsilon_2 / 2}
\le N^{1 - \varepsilon/2 + 3\varepsilon_2 / 2},
\]
since $QR = N^{\vartheta(\alpha)} \le N^{1 - \alpha - \varepsilon} = K N^{-\varepsilon}$ by~\eqref{eq:1.1}.

In $J_1$ for $q_1 \ne q_2$, the congruences $p_1 n \equiv N \pmod{q_1 r}$ and $p_1' n \equiv N \pmod{q_2 r}$ are compatible if and only if $p_1 \equiv p_1' \pmod{gr}$, in which case they combine into a unique congruence $n \equiv n_0 \pmod{\tilde{q}_1 \tilde{q}_2 g r}$. Applying Poisson summation modulo $\tilde{q}_1 \tilde{q}_2 g r$ to the sum over $n$, we see that the term $h = 0$ gives
\[
U_1 = K_1 \widehat{\omega}_1(0) \sum_{\substack{r, q_1, q_2 \\ q_1 \ne q_2}} \omega\!\left(\frac{r}{R'}\right) \frac{\lambda_{q_1}\overline{\lambda_{q_2}}}{\tilde{q}_1 \tilde{q}_2 g r} \sum_{(u, gr) = 1} \pi(I_1^*; gr, u)^2.
\]
The diagonal terms $q_1 = q_2$ (where $gr = qr > \frac{1}{2}M$, so $\pi(I_1^*; qr, u) \in \{0, 1\}$) contribute $O(N \mathscr{L}^2)$ to each of $U_1, U_2, U_3$, and hence $O(N(R'/M)^{1/2} \mathscr{L})$ to $|W|$. Including $q_1 = q_2$ in $U_1$ up to $O(N \mathscr{L}^2)$ and forming $U = U_1 - 2U_2 + U_3$, we obtain
\begin{multline*}
U = K_1 \widehat{\omega}_1(0) \sum_{g \le Q'} \sum_{\substack{\tilde{q}_1, \tilde{q}_2 \sim Q'/g \\ (\tilde{q}_1, \tilde{q}_2) = 1}} \frac{\lambda_{g\tilde{q}_1}\overline{\lambda_{g\tilde{q}_2}}}{\tilde{q}_1 \tilde{q}_2}\\
\times \sum_{\substack{r \ge 1 \\ (r, q_1 q_2 N) = 1}} \omega\!\left(\frac{r}{R'}\right) \frac{1}{gr} \sum_{(u, gr) = 1} \left(\pi(I_1^*; gr, u) - \frac{\pi(I_1^*)}{\varphi(gr)}\right)^2 + O(N \mathscr{L}^2).
\end{multline*}

For $g > M / R'$, we have $gr \ge \frac{1}{2} g R' > \frac{1}{2} M > \eta_1 M_1$, so $\pi(I_1^*; gr, u) \in \{0, 1\}$. The inner sum over $u$ is therefore at most $\pi(I_1^*) + \pi(I_1^*)^2 / \varphi(gr) \ll M$. Summing over $g > M/R'$, $\tilde{q}_1, \tilde{q}_2 \sim Q'/g$, and $r \asymp R'$ yields $O(N \mathscr{L})$, contributing $O(N(R'/M)^{1/2} \mathscr{L}^{1/2})$ to $|W|$.

Let $U_0$ denote the part of $U$ with $g \le M / R'$. Set $m = gr \in [\frac{1}{2}R', \frac{5}{2}M]$. Using $\sum_{\tilde{q}_1, \tilde{q}_2 \sim Q'/g} (\tilde{q}_1 \tilde{q}_2)^{-1} \ll 1$ and the fact that $I_1^*$ differs from $I_1$ by at most three primes, we get
\[
U_0 \ll K \sum_{\frac{1}{2}R' \le m \le \frac{5}{2}M} \frac{\tau(m)}{m} \sum_{(u, m) = 1} \left(\pi(I_1; m, u) - \frac{\pi(I_1)}{\varphi(m)}\right)^2 + K \mathscr{L}^2.
\]
Splitting $[\frac{1}{2}R', \frac{5}{2}M]$ into $O(\mathscr{L})$ dyadic intervals and applying Lemma~\ref{lem:4}(2) with $B = 2A + 2$ yields
\[
U_0 \ll K \mathscr{L} \left(M \mathscr{L}^{2A + 6} + \frac{M^2}{R' \mathscr{L}^{2A + 2}}\right) + K \mathscr{L}^2
\ll N \mathscr{L}^{2A + 7} + \frac{N M}{R' \mathscr{L}^{2A + 1}}.
\]
Multiplying by $R' K$ and taking square roots gives
\[
\bigl(R' K \cdot U\bigr)^{1/2}
\ll N \left(\frac{R'}{M}\right)^{1/2} \mathscr{L}^{A + 7/2} + \frac{N}{\mathscr{L}^{A + 1/2}}
\ll \frac{N}{\mathscr{L}^A}.
\]

\subsection{The case \texorpdfstring{$\ell = 0$}{l = 0}}

It remains to estimate the terms with $h \ne 0$ in $J_1$ for $q_1 \ne q_2$. Fix $g = (q_1, q_2) \le Q'$ and put $Q_g = Q'/g$. The modulus of Poisson summation in $n$ is $\tilde{q}_1 \tilde{q}_2 g r \asymp Q'^2 R' / g$, so we set the summation bound
\[
H_g = \frac{Q'^2 R'}{g K_1} N^{\varepsilon_2}.
\]
For any fixed $C > 0$, terms with $|h| > H_g$ contribute $O(N^{-C})$; if $H_g < 1$, all terms with $h \ne 0$ are negligible. Assume $H_g \ge 1$, and write $p_1' = p_1 + \ell g r$ with $|\ell| \le M_g = \frac{2 \eta_1 M_1}{g R'} \le \frac{M}{2 g R'}$.

Consider first the terms with $\ell = 0$ ($p_1 = p_1'$, $q_1 \ne q_2$). Then $p_1 n_0 \equiv N \pmod{\tilde{q}_1 \tilde{q}_2 g r}$, so by reciprocity
\[
\frac{h n_0}{\tilde{q}_1 \tilde{q}_2 g r} \equiv \frac{h N}{p_1 \tilde{q}_1 \tilde{q}_2 g r} - \frac{h N (\tilde{q}_1 \tilde{q}_2 g r)^*}{p_1} \pmod 1.
\]
Here $\left|\frac{h N}{p_1 \tilde{q}_1 \tilde{q}_2 g r}\right| \ll \frac{H_g N}{M_1 (Q'^2 R' / g)} = \frac{N}{M_1 K_1} N^{\varepsilon_2} \ll N^{\varepsilon_2}$ uniformly in $g$. Let $E_1$ denote the total contribution of the terms with $\ell = 0$ and $h \ne 0$ to $J_1$.

If $R' \le M^{1/2}$, then
\[
Q' R' \le Q M^{1/2} = N^{\vartheta(\alpha) - \alpha/2 + \varepsilon_1} \le N^{\frac{1}{2} - \frac{5}{18}\alpha},
\]
because $\frac{2\alpha - 1/2}{9} < \frac{2\alpha}{9}$ and $\varepsilon_1 < \frac{\varepsilon}{2}$. Estimating $E_1$ trivially in this case gives
\[
E_1 \ll \sum_{g \le Q'} \frac{g K_1}{Q'^2 R'} \cdot \left(\frac{Q'}{g}\right)^2 R' M H_g
= \sum_{g \le Q'} \frac{1}{g^2} Q'^2 R' M N^{\varepsilon_2}
\ll Q'^2 R' M N^{\varepsilon_2},
\]
whose contribution to $|W|$ is $O\bigl((R' K \cdot Q'^2 R' M N^{\varepsilon_2})^{1/2}\bigr) = O(N^{1/2} Q' R' N^{\varepsilon_2/2}) \ll N^{1 - \frac{5}{18}\alpha + \varepsilon_2/2}$.

Now assume $R' > M^{1/2}$. Fix $g, \tilde{q}_1, \tilde{q}_2, p_1, h$ and write the inner sum over $r$ as
\[
\sum_{\substack{r \ge 1 \\ (r, \tilde{q}_1 \tilde{q}_2 g N) = 1}} F\!\left(\frac{r}{R'}\right) e\!\left(-\frac{h N (\tilde{q}_1 \tilde{q}_2 g r)^*}{p_1}\right),
\]
where
\[
F(y) = \omega(y)\, \widehat{\omega}_1\!\left(\frac{h K_1}{\tilde{q}_1 \tilde{q}_2 g R' y}\right) e\!\left(\frac{h N}{p_1 \tilde{q}_1 \tilde{q}_2 g R' y}\right).
\]
The function $F$ is supported on $[\frac{1}{2}, \frac{5}{2}]$ and satisfies $F^{(k)}(y) \ll N^{k \varepsilon_2}$ for every integer $k \ge 0$, whence $\widehat{F}(t) \ll (1 + |t| / N^{\varepsilon_2})^{-B}$ for every fixed $B \ge 1$.

Remove $(r, \tilde{q}_1 \tilde{q}_2 g N) = 1$ by M\"obius inversion: write $r = d r_1$ with $d \mid \tilde{q}_1 \tilde{q}_2 g N$. Note that $(d, p_1) = 1$ since $p_1 \in I_1^*$ and $p_1 \nmid q_1 q_2 N$. Applying Poisson summation modulo the prime $p_1$ to $r_1 \in \mathbb{Z}$ gives
\[
\sum_{d \mid \tilde{q}_1 \tilde{q}_2 g N} \mu(d)\, \frac{R'}{d p_1} \sum_{j \in \mathbb{Z}} \widehat{F}\!\left(\frac{j R'}{d p_1}\right) S\!\left(-h N (\tilde{q}_1 \tilde{q}_2 g d)^*,\; j;\; p_1\right).
\]
Since $1 \le |h| \le H_g \le \frac{Q^2 R}{\delta K} N^{\varepsilon_2} < \delta^{-1} Q N^{-\varepsilon + \varepsilon_2} < \delta M < p_1$ for sufficiently large $N$ and $(p_1, N) = 1$, we have $(h N, p_1) = 1$.

For $j = 0$, we have $|S(-h N (\tilde{q}_1 \tilde{q}_2 g d)^*, 0; p_1)| = 1$, contributing $O\bigl(\frac{R'}{d p_1}\bigr) = O(1)$ (as $R' < \delta M < p_1$). For $j \ne 0$, truncating at $|j| \le \frac{d p_1}{R'} N^{2\varepsilon_2}$ and applying Weil's bound~\cite{Weil1948}, $|S(\dots, j; p_1)| \le 2 p_1^{1/2}$, gives $O(M^{1/2} N^{2\varepsilon_2})$ for each $d$. Summing over $d \mid \tilde{q}_1 \tilde{q}_2 g N$ bounds the $r$-sum by $O(M^{1/2} N^{3\varepsilon_2})$, so
\[
E_1 \ll \sum_{g \le Q'} \frac{g K_1}{Q'^2 R'} \cdot \left(\frac{Q'}{g}\right)^2 M H_g \cdot M^{1/2} N^{3\varepsilon_2}
\ll Q'^2 M^{3/2} N^{4\varepsilon_2}.
\]
The resulting contribution to $|W|$ is
\[
\ll \bigl(R' K \cdot Q'^2 M^{3/2} N^{4\varepsilon_2}\bigr)^{1/2}
= N \left(\frac{Q'^2 R'}{K M^{1/2}}\right)^{1/2} N^{2\varepsilon_2}
\le N \left(\frac{QR \cdot Q}{K M^{1/2}}\right)^{1/2} N^{2\varepsilon_2}.
\]
Since $QR \cdot Q / (K M^{1/2}) = N^{2\vartheta(\alpha) - 1 - \alpha/2 + \varepsilon_1}$ and $2(\vartheta(\alpha) - \frac{1}{2}) \le \frac{4\alpha - 1}{9} - 2\varepsilon < \frac{\alpha}{2} - 2\varepsilon$ for all $\alpha \in (\frac{1}{4}, \frac{1}{2})$, this contribution is $O(N^{1 - \varepsilon/2})$.

\subsection{The off-diagonal terms \texorpdfstring{$\ell \ne 0$}{l != 0}}

Finally, consider the terms with $\ell \ne 0$. Since $|p_1' - p_1| < \eta_1 M_1 \le \frac{1}{4}M$ and $r \ge \frac{1}{2}R'$, this requires $g \le M / (2R')$, and $p_1, p_1' = p_1 + \ell g r$ are distinct primes in $I_1^*$, so $(p_1, p_1') = 1$. Applying Lemma~\ref{lem:1} to the pairwise coprime moduli $\tilde{q}_1, \tilde{q}_2, g r$ gives
\[
\frac{h n_0}{\tilde{q}_1 \tilde{q}_2 g r} \equiv \frac{h N}{g r p_1 \tilde{q}_1 \tilde{q}_2} - \frac{h \ell N (\tilde{q}_1 (p_1 + \ell g r))^*}{p_1 \tilde{q}_2} \pmod 1.
\]

Write $\widehat{\omega}_1(v) = \int_{1 - \delta/4}^{1 + \eta_2 + \delta/4} \omega_1(x) e(-vx)\, dx$ and combine $\widehat{\omega}_1$ with the first exponential factor:
\[
\widehat{\omega}_1\!\left(\frac{h K_1}{\tilde{q}_1 \tilde{q}_2 g r}\right) e\!\left(\frac{h N}{g r p_1 \tilde{q}_1 \tilde{q}_2}\right)
= \int_{1 - \delta/4}^{1 + \eta_2 + \delta/4} \omega_1(x)\, e\!\left(\frac{h}{\tilde{q}_1} \cdot \frac{N - K_1 p_1 x}{g r p_1 \tilde{q}_2}\right) dx.
\]
For $1 \le |h| \le H_g$, $\tilde{q}_1, \tilde{q}_2 \sim Q_g$, $r \asymp R'$, $p_1 \in I_1^*$, and $x \in \operatorname{supp}\omega_1$, we have $0 < N - K_1 p_1 x < N$, $|h/\tilde{q}_1| \le A_g = H_g / Q_g$, and $\left|\frac{N - K_1 p_1 x}{g r p_1 \tilde{q}_2}\right| \le B_g = \frac{2N}{g R' M_1 Q_g}$, with $T = A_g B_g = \frac{2 N}{M_1 K_1} N^{\varepsilon_2} \ll N^{\varepsilon_2}$. Applying Lemma~\ref{lem:2} with $\xi = \frac{h}{\tilde{q}_1 A_g}$ and $\eta = \frac{N - K_1 p_1 x}{g r p_1 \tilde{q}_2 B_g}$ separates $(h, \tilde{q}_1)$ from $(\ell, p_1, r, \tilde{q}_2)$ at a cost of $O(T) = O(N^{\varepsilon_2})$.

Denote by $E_1(g)$ the $\ell \ne 0$ contribution of a fixed $g \le M / (2R')$. Then $E_1(g) \ll \frac{g K_1}{Q'^2 R'} N^{\varepsilon_2} \sup |S_g|$, where
\begin{multline*}
S_g = \sum_{1 \le |\ell| \le M_g} \sum_{p_1 \in I_1^*} \sum_{r \ge 1} \omega\!\left(\frac{r}{R'}\right) \sum_{\tilde{q}_2 \sim Q_g} \alpha(\ell, p_1, r, \tilde{q}_2)\\
\times \sum_{1 \le |h| \le H_g} \sum_{\substack{\tilde{q}_1 \sim Q_g \\ (\tilde{q}_1, p_1 \tilde{q}_2 g r) = 1}} \beta(h, \tilde{q}_1)\, e\!\left(-\frac{h \ell N (\tilde{q}_1 (p_1 + \ell g r))^*}{p_1 \tilde{q}_2}\right),
\end{multline*}
with $|\alpha(\ell, p_1, r, \tilde{q}_2)| \le 1$, $|\beta(h, \tilde{q}_1)| \le 1$, and $\alpha$ supported on $(p_1 + \ell g r, p_1 \tilde{q}_2) = 1$.

Apply the Cauchy--Schwarz inequality with $(\ell, p_1, r, \tilde{q}_2)$ on the outside. The number of outer tuples is $O(M_g M R' Q_g) = O(M^2 Q' / g^2)$. Dropping the primality of $p_1, p_1'$ and the weight $\alpha$, while keeping $(p_1 + \ell g r, p_1 \tilde{q}_2) = 1$ and $\omega(r/R')$, we obtain
\[
|S_g|^2 \ll \frac{M^2 Q'}{g^2} \sum_{1 \le |\ell| \le M_g} \sum_{1 \le |h_1|, |h_2| \le H_g} \sum_{\tilde{q}_1, \tilde{q}_1' \sim Q_g} \beta(h_1, \tilde{q}_1)\overline{\beta(h_2, \tilde{q}_1')}\, T_g(\ell; h_1, \tilde{q}_1, h_2, \tilde{q}_1'),
\]
where, setting $\Delta = h_2 \tilde{q}_1 - h_1 \tilde{q}_1'$,
\[
T_g = \sum_{\substack{\tilde{q}_2 \sim Q_g \\ (\tilde{q}_2, \tilde{q}_1 \tilde{q}_1') = 1}} \sum_{\substack{p_1 \sim M_1 \\ (p_1, \tilde{q}_1 \tilde{q}_1') = 1}} \sum_{\substack{r \ge 1 \\ (r, \tilde{q}_1 \tilde{q}_1') = 1 \\ (p_1 + \ell g r,\, p_1 \tilde{q}_2) = 1}} \omega\!\left(\frac{r}{R'}\right) e\!\left(\frac{\ell N \Delta\,(\tilde{q}_1 \tilde{q}_1' (p_1 + \ell g r))^*}{p_1 \tilde{q}_2}\right).
\]

On the diagonal $\Delta = 0$ (that is, $h_2 \tilde{q}_1 = h_1 \tilde{q}_1'$), each pair $(h_1, \tilde{q}_1')$ determines the nonzero integer $h_1 \tilde{q}_1'$, and hence at most $\tau(|h_1| \tilde{q}_1') \ll N^{\varepsilon_2}$ pairs $(h_2, \tilde{q}_1)$, while $|T_g| \ll M Q_g R'$. Thus the diagonal contribution $S_{g, 1}$ to $|S_g|$ satisfies
\[
S_{g, 1} \ll \left(\frac{M^2 Q'}{g^2} \cdot M_g H_g Q_g \cdot M Q_g R' N^{\varepsilon_2}\right)^{1/2}
= \frac{1}{g^{5/2}} M^2 Q'^{3/2} H_g^{1/2} N^{\varepsilon_2/2}.
\]
Multiplying by $\frac{g K_1}{Q'^2 R'} N^{\varepsilon_2}$, summing over $g \ge 1$, and inserting into~\eqref{eq:3.1} gives a contribution to $|W(N; Q', R')|$ of at most
\[
\ll \left(R' K \sum_{g \ge 1} \frac{1}{g^2} \frac{M^2 K^{1/2} Q'^{1/2}}{R'^{1/2}} N^{2\varepsilon_2}\right)^{1/2}
\ll N \left(\frac{Q' R'}{K}\right)^{1/4} N^{\varepsilon_2}
\le N \left(\frac{QR}{K}\right)^{1/4} N^{\varepsilon_2}
\le N^{1 - \varepsilon/4 + \varepsilon_2}.
\]

For the off-diagonal terms $\Delta \ne 0$, remove $(r, \tilde{q}_1 \tilde{q}_1') = 1$ by M\"obius inversion: write $r = d r_1$ with $d \mid \tilde{q}_1 \tilde{q}_1'$. Since $(\tilde{q}_1 \tilde{q}_1', p_1 \tilde{q}_2) = 1$, we have $(d, p_1 \tilde{q}_2) = 1$ automatically. Set $P_0 = M_1$, $Q_0 = Q_g$, $R_0 = R'$, $\ell_0 = \ell g$, $c = \ell N \Delta$, and $k = \tilde{q}_1 \tilde{q}_1'$. Then $|\ell_0| R_0 \le g M_g R' = 2 \eta_1 M_1 \le 2 M_1 \le 2 P_0 Q_0$ and $(kd, p_1 \tilde{q}_2) = 1$, so Lemma~\ref{lem:3} applies to each $d \mid \tilde{q}_1 \tilde{q}_1'$ and yields
\[
|T_g| \ll \sum_{d \mid \tilde{q}_1 \tilde{q}_1'} \bigl(R' + (M_1 Q_g)^{3/2}\bigr) N^{\varepsilon_2}
\ll (M Q_g)^{3/2} N^{2\varepsilon_2}.
\]

Summing over $\ell, h_1, h_2, \tilde{q}_1, \tilde{q}_1'$ shows that the off-diagonal contribution $S_{g, 2}$ to $|S_g|$ satisfies
\[
S_{g, 2} \ll \left(\frac{M^2 Q'}{g^2} \cdot M_g H_g^2 Q_g^2 \cdot (M Q_g)^{3/2} N^{2\varepsilon_2}\right)^{1/2}
\ll g^{-17/4} \frac{M^{9/4} Q'^{17/4} R'^{1/2}}{K} N^{2\varepsilon_2}.
\]
Multiplying by $\frac{g K_1}{Q'^2 R'} N^{\varepsilon_2}$, summing over $g \ge 1$ (since $\sum_{g \ge 1} g^{-13/4} < \infty$), and inserting into~\eqref{eq:3.1}, we bound the off-diagonal contribution to $|W(N; Q', R')|$ by
\begin{multline*}
\ll \left(R' K \cdot \frac{M^{9/4} Q'^{9/4}}{R'^{1/2}} N^{3\varepsilon_2}\right)^{1/2}
= N \left(\frac{R'^{1/2} M^{1/4} Q'^{9/4}}{K}\right)^{1/2} N^{3\varepsilon_2/2}\\
\le N \left(\frac{R^{1/2} M^{1/4} Q^{9/4}}{K}\right)^{1/2} N^{3\varepsilon_2/2}.
\end{multline*}
With $M = N^\alpha$, $K = N^{1 - \alpha}$, $R = N^{\alpha - \varepsilon_1}$, and $Q = N^{\vartheta(\alpha) - \alpha + \varepsilon_1}$, the exponent of $N$ inside the parentheses is
\[
\frac{\alpha - \varepsilon_1}{2} + \frac{\alpha}{4} + \frac{9}{4}\bigl(\vartheta(\alpha) - \alpha + \varepsilon_1\bigr) - (1 - \alpha)
= \frac{9}{4}\left(\vartheta(\alpha) - \frac{1}{2}\right) - \frac{2\alpha - \frac{1}{2}}{4} + \frac{7}{4}\varepsilon_1
\le -\frac{9}{4}\varepsilon + \frac{7}{4}\varepsilon_1 < -\varepsilon,
\]
by~\eqref{eq:1.1} and $\varepsilon_1 < \frac{\varepsilon}{2}$. Since $\varepsilon_2 \le \frac{\varepsilon}{16}$, this contribution is $O(N^{1 - \varepsilon/4})$. Combining all estimates completes the proof of Theorem~\ref{thm:1}. \hfill\qedsymbol

\section{Proofs of Theorems~\ref{thm:2} and~\ref{thm:3}}

\begin{proof}[Proof of Theorem~\ref{thm:2}]
Set $I_1 = (\frac{1}{2}N^{0.452}, \frac{3}{4}N^{0.452}]$ and $I_2 = (\frac{1}{2}N^{0.548}, N^{0.548}]$, and let $I_1^*$ be obtained from $I_1$ by removing the at most two prime divisors of $N$ lying in $I_1$. Consider the sequence
\[
\mathcal{A} = \bigl\{N - p_1 p_2 : p_1 \in I_1^*,\; p_2 \in I_2\bigr\}.
\]
Every $n \in \mathcal{A}$ satisfies $\frac{1}{4} N \le n < N$, and $X = |\mathcal{A}| = \pi(I_1^*)\pi(I_2) \asymp N / \mathscr{L}^2$. For any squarefree $d \le N^{0.544}$, we have
\[
|\mathcal{A}_d| = \#\{n \in \mathcal{A} : d \mid n\} = g(d) X + r(\mathcal{A}, d),
\]
where $g(d) = \frac{1}{\varphi(d)}$ if $(d, N) = 1$ and $g(d) = 0$ if $(d, N) > 1$. Indeed, if $(d, N) > 1$ and $p \mid (d, N)$, then $p \mid (N - p_1 p_2)$ would force $p \mid p_1 p_2$, which is impossible since $p_1 \nmid N$ and $p_2 > \frac{1}{2} N^{0.548} > N^{0.544} \ge d$; hence $|\mathcal{A}_d| = 0$ identically. Thus $\mathcal{A}$ has sieve dimension $\kappa = 1$ with sifting product
\[
V(z) = \prod_{p < z} \bigl(1 - g(p)\bigr) \asymp \frac{\mathfrak{S}(N)}{\ln z}.
\]

Apply Richert's weighted sieve~\cite{Richert1969,HalberstamRichert1974} with parameters $z_1 = N^{1/8.6}$, $z_2 = N^{0.479}$, $u = 1/0.479$, and $\lambda_R = \frac{1}{3 - u}$:
\begin{equation}\label{eq:4.1}
\mathcal{W}(\mathcal{A}, z_1, z_2) = S(\mathcal{A}, z_1) - \lambda_R \sum_{z_1 \le p < z_2} \left(1 - u\frac{\ln p}{\mathscr{L}}\right) S(\mathcal{A}_p, z_1),
\end{equation}
where $S(\mathcal{B}, z_1) = \#\{n \in \mathcal{B} : (n, P(z_1)) = 1\}$ and $P(z_1) = \prod_{p < z_1} p$. Since $z_1 z_2^2 = N^{1/8.6 + 0.958} > N$, no integer $n \in \mathcal{A}$ with $(n, P(z_1)) = 1$ and $\Omega(n) \ge 3$ can have two prime factors $\ge z_2$. Moreover, the number of pairs $(p_1, p_2) \in I_1^* \times I_2$ for which $p^2 \mid (N - p_1 p_2)$ for some prime $p \in [z_1, N^{1/2}]$ is at most
\[
\sum_{z_1 \le p \le N^{1/2}} \sum_{p_1 \in I_1^*} \left(\frac{K}{p^2} + 1\right)
\ll \frac{N}{z_1} + M N^{1/2}
\ll N^{0.952} = o\!\left(\frac{N}{\mathscr{L}^3}\right).
\]
For every remaining squarefree $n \in \mathcal{A}$ with $(n, P(z_1)) = 1$ and $\Omega(n) \ge 3$, the weight in~\eqref{eq:4.1} does not exceed
\[
1 - \lambda_R \sum_{\substack{p \mid n \\ z_1 \le p < z_2}} \left(1 - u\frac{\ln p}{\mathscr{L}}\right)
\le 1 - \lambda_R \bigl(\Omega(n) - u\bigr) \le 1 - \lambda_R(3 - u) = 0,
\]
so $\#(\mathcal{A} \cap \mathcal{P}_2) \ge \mathcal{W}(\mathcal{A}, z_1, z_2) + O(N^{0.952})$.

Bound $S(\mathcal{A}, z_1)$ from below using Iwaniec's well-factorable linear sieve~\cite{Iwaniec1980} of level $D = N^{0.544}$. Apply Theorem~\ref{thm:1} with $\alpha = 0.452$, $\delta = \frac{1}{4}$, $\varepsilon = \frac{1}{1125}$, $\varepsilon_1 = 0.0004 < \frac{\varepsilon}{2}$, $Q = N^{0.0924}$, $R = N^{0.4516}$, and $A = 7$. Splitting $q \le Q$ and $r \le R$ into $O(\mathscr{L}^2)$ dyadic ranges $q \sim Q'$, $r \sim R'$ yields a remainder $O(N \mathscr{L}^{-5})$ (note that removing the at most two primes $p_1 \mid N$ from $I_1$ changes the remainder by $O(N^{0.548 + \varepsilon})$).

For the sum over $p \in [z_1, z_2)$ in~\eqref{eq:4.1}, split the range at $P_* = N^{0.451}$. On $[z_1, P_*]$, fix a small $\delta_0 > 0$ and partition $[z_1, P_*]$ into $O(\delta_0^{-1} \mathscr{L})$ subintervals $J_m = [P_m, (1 + \delta_0)P_m)$. For sufficiently large $N$, we have $(1 + \delta_0) P_m \le (1 + \delta_0) P_* \le R$, so $D_m = D / ((1 + \delta_0)P_m) = Q \cdot \frac{R}{(1 + \delta_0)P_m}$ with $\frac{R}{(1 + \delta_0)P_m} \ge 1$.

On each subinterval $J_m$, apply the same Iwaniec well-factorable upper-bound linear sieve weight $\lambda_m^+(d)$ of level $D_m$ to every $S(\mathcal{A}_p, z_1)$ with $p \in J_m$ (using monotonicity $S(\mathcal{A}_p, z_1) \le S(\mathcal{A}_p, D_m^{1/2})$ whenever $D_m < z_1^2$). Each $\lambda_m^+(d)$ is a finite sum of convolutions $\lambda^{(m)} * \rho^{(m)}$ supported on $q \le Q$ and $r_1 \le R / ((1 + \delta_0)P_m)$, where $\lambda^{(m)}(q)$ depends only on $m$ and not on $p$. Setting $r = p r_1 \le R$ gives a squarefree modulus $qr = pd$ with $q \le Q$ and $r \le R$. Since $r_1 \mid P(z_1)$ and $p \ge z_1$, the factorization $r = p r_1$ is unique, so the induced coefficient $\nu_r^{(m)} = \bigl(1 - u\frac{\ln p}{\mathscr{L}}\bigr)\rho^{(m)}(r_1)$ depends only on $r$ and satisfies $|\nu_r^{(m)}| \le 1$. Applying Theorem~\ref{thm:1} with $A = 7$ over $O(\mathscr{L}^2)$ dyadic ranges $q \sim Q'$, $r \sim R'$ on each of the $O(\delta_0^{-1} \mathscr{L})$ intervals $J_m$ bounds the total remainder over $p \in [z_1, P_*]$ by $O_{\delta_0}(N \mathscr{L}^{-4})$.

For $p \in (P_*, z_2)$, apply the upper-bound linear sieve of level $D_0 / p$ with $D_0 = N^{1/2} \mathscr{L}^{-6}$ (using $S(\mathcal{A}_p, z_1) \le S(\mathcal{A}_p, (D_0/p)^{1/2})$ since $D_0/p < z_1^2$). Every resulting modulus $a = pd$ satisfies $a \le D_0$, and the factorization $a = pd$ with $d \mid P(z_1)$ and $p > P_* > z_1$ is unique. Lemma~\ref{lem:4}(1) with $A = 4$ therefore bounds the total remainder over $p \in (P_*, z_2)$ by $O(N \mathscr{L}^{-4})$.

In terms of the standard linear sieve functions $f(s)$ and $F(s)$~\cite{HalberstamRichert1974} (noting that monotonicity for $D_p < z_1^2$ yields the same upper bound with $F(s) = 2e^{\gamma_0}/s$ for all $0 < s \le 3$), letting $\delta_0 \to 0^+$ gives
\begin{multline*}
\frac{\mathcal{W}(\mathcal{A}, z_1, z_2)}{X V(z_1)}
\ge f(0.544 \cdot 8.6)
- \lambda_R \int_{1/8.6}^{0.451} \frac{1 - ut}{t}\, F\bigl(8.6(0.544 - t)\bigr)\, dt\\
- \lambda_R \int_{0.451}^{0.479} \frac{1 - ut}{t}\, F\bigl(8.6(\tfrac{1}{2} - t)\bigr)\, dt + o(1).
\end{multline*}
Recall from~\cite[Ch.~8]{HalberstamRichert1974} that $F(s) = 2e^{\gamma_0}/s$ for $0 < s \le 3$, while on $[3, 5]$ and $[4, 6]$ the delay-differential relations $(sF(s))' = f(s - 1)$ and $(sf(s))' = F(s - 1)$ yield
\begin{align*}
F(s) &= \frac{2e^{\gamma_0}}{s}\left(1 + \int_2^{s - 1} \frac{\ln(v - 1)}{v}\, dv\right) && (3 \le s \le 5),\\
f(s) &= \frac{1}{s}\left(2e^{\gamma_0}\ln 3 + \int_3^{s - 1} F(v)\, dv\right) && (4 \le s \le 6).
\end{align*}
Numerical evaluation of these explicit integrals gives $f(0.544 \cdot 8.6) = 0.99593\dots > 0.9959$, while the two subtracted integrals are $0.97171\dots < 0.9718$ and $0.02096\dots < 0.021$, respectively. Hence
\[
\frac{\mathcal{W}(\mathcal{A}, z_1, z_2)}{X V(z_1)} \ge 0.9959 - 0.9718 - 0.021 + o(1) = 0.0031 + o(1) > 0.
\]
Since $X V(z_1) \gg N / \mathscr{L}^3$, this proves Theorem~\ref{thm:2}.
\end{proof}

\begin{proof}[Proof of Theorem~\ref{thm:3}]
Fix a small $\delta \in (0, \frac{1}{16})$ and partition the interval $[\frac{1}{4} + \delta, \frac{1}{2} - \delta]$ into $m_0$ subintervals $[\alpha_{j-1}, \alpha_j]$ of length $\eta_0 \le \frac{\delta}{4}$, taking $\alpha = \frac{5}{11}$ as one of the partition points. The boundary regions where $p_1 \in (N^{1/4}, N^{1/4+\delta}) \cup (N^{1/2-\delta}, N^{1/2})$, or $p_1 p_2 \le \delta N$, or $(1 - \delta)N < p_1 p_2 < N$ contribute $O(\delta\, \mathfrak{S}(N) N / \mathscr{L}^2)$ in total by the standard upper-bound linear sieve of level $N^{1/2} \mathscr{L}^{-5}$.

For each $1 \le j \le m_0$, cover the remaining region $N^{\alpha_{j-1}} \le p_1 < N^{\alpha_j}$, $\delta N < p_1 p_2 \le (1 - \delta)N$ by $O_{\delta,\eta_0}(\mathscr{L})$ rectangles $I_1 \times I_2$ with subintervals $I_1 = (M_1, (1 + \eta_0)M_1]$ and $I_2 = (K_1, (1 + \eta_0)K_1]$ satisfying $(1 + \eta_0)^2 M_1 K_1 \le (1 - \frac{\delta}{2})N$. For each rectangle, set $\tilde{\alpha} = (\ln M_1)/\mathscr{L} \in [\alpha_{j-1}, \alpha_j]$ and $\vartheta_j = \min\bigl(\vartheta(\alpha_{j-1}), \vartheta(\alpha_j)\bigr) \le \vartheta(\tilde{\alpha})$.

Since Theorem~\ref{thm:1} holds uniformly for $\tilde{\alpha} \in [\frac{1}{4} + \delta, \frac{1}{2} - \delta]$, applying it at parameter $\tilde{\alpha}$ with $A = 6$ (and a dyadic decomposition over $q \le Q$, $r \le R$) supplies a level of distribution $D_j = N^{\vartheta_j}$ on each rectangle, with total remainder $O_{\delta,\eta_0}(N \mathscr{L}^{-3}) = o(N/\mathscr{L}^2)$ across all rectangles. By the prime number theorem, the number of pairs $(p_1, p_2)$ in the $j$-th range is
\[
\sum_{N^{\alpha_{j-1}} \le p_1 < N^{\alpha_j}} \pi\!\left(\frac{N}{p_1}\right)
= \bigl(1 + o(1)\bigr)\,\frac{N}{\mathscr{L}} \int_{\alpha_{j-1}}^{\alpha_j} \frac{d\alpha}{\alpha(1 - \alpha)}.
\]
Applying Iwaniec's well-factorable upper-bound linear sieve~\cite{Iwaniec1980} with sifting parameter $z_j = D_j^{1/2}$ (so $s = 2$, $F(2) = e^{\gamma_0}$, and $F(2) V(z_j) = (1 + o(1)) \frac{2\mathfrak{S}(N)}{\vartheta_j \mathscr{L}}$) to each rectangle yields
\begin{multline*}
\#\bigl\{(p_1, p_2) : N^{\alpha_{j-1}} \le p_1 < N^{\alpha_j},\; \delta N < p_1 p_2 \le (1 - \delta)N,\; N - p_1 p_2 \text{ prime}\bigr\}\\
\le \bigl(1 + O(\eta_0)\bigr)\,\mathfrak{S}(N)\,\frac{N}{\mathscr{L}^2} \int_{\alpha_{j-1}}^{\alpha_j} \frac{2}{\vartheta_j}\,\frac{d\alpha}{\alpha(1 - \alpha)}.
\end{multline*}

Summing over $1 \le j \le m_0$ and letting $\eta_0 \to 0^+$, $\varepsilon \to 0^+$, and $\delta \to 0^+$ gives
\[
A_2^*(N) \le \bigl(1 + o(1)\bigr)\,\mathfrak{S}(N)\,\frac{N}{\mathscr{L}^2} \int_{1/4}^{1/2} \frac{2}{\vartheta_0(\alpha)}\,\frac{d\alpha}{\alpha(1 - \alpha)}.
\]
Splitting the integral at $\alpha = \frac{5}{11}$ and expanding in partial fractions yields
\begin{align*}
\int_{1/4}^{5/11} \frac{9\, d\alpha}{\alpha(1 - \alpha)(\alpha + 2)}
&= \left[\frac{9}{2}\ln\alpha - 3\ln(1 - \alpha) - \frac{3}{2}\ln(\alpha + 2)\right]_{1/4}^{5/11} = \ln\!\left(\frac{625\sqrt{15}}{72}\right),\\
\int_{5/11}^{1/2} \frac{2\, d\alpha}{\alpha(1 - \alpha)^2}
&= \left[2\ln\frac{\alpha}{1 - \alpha} + \frac{2}{1 - \alpha}\right]_{5/11}^{1/2} = \frac{1}{3} + \ln\!\left(\frac{36}{25}\right),
\end{align*}
whence $C_0 = \frac{1}{3} + \ln\!\left(\frac{25\sqrt{15}}{2}\right) = 4.21308\dots$.
\end{proof}

\end{document}